\documentclass[11pt,a4paper]{article}
\usepackage[T1]{fontenc}
\usepackage[utf8]{inputenc}
\usepackage[margin=22mm,headheight=14pt]{geometry}
\usepackage{amsmath,amssymb,amsthm,mathtools}
\IfFileExists{newtxmath.sty}{\usepackage{newtxtext,newtxmath}}{\usepackage{lmodern}}
\usepackage{mathrsfs}
\usepackage{microtype}
\usepackage{fancyhdr}
\usepackage[hidelinks,unicode]{hyperref}
\allowdisplaybreaks[2]
\fancypagestyle{plain}{\fancyhf{}\fancyfoot[C]{\small\thepage}} 
\newtheorem{theorem}{Theorem}[section]
\newtheorem{conjecture}[theorem]{Conjecture}
\newtheorem{proposition}[theorem]{Proposition}
\newtheorem{lemma}[theorem]{Lemma}

\theoremstyle{definition}
\newtheorem{definition}[theorem]{Definition}
\theoremstyle{remark}
\newtheorem{remark}[theorem]{Remark}
\numberwithin{equation}{section}
\newcommand{\R}{\mathbb R}
\newcommand{\C}{\mathbb C}
\newcommand{\Z}{\mathbb Z}
\newcommand{\dd}{\,\mathrm d}
\newcommand{\ii}{\mathrm i}
\newcommand{\Hs}[1]{\dot H^{#1}}
\newcommand{\norm}[2]{\lVert#1\rVert_{#2}}

\newcommand{\la}{\lesssim}
\newcommand{\lau}{\lesssim_u}
\newcommand{\Div}{\operatorname{div}}
\newcommand{\Real}{\operatorname{Re}}
\newcommand{\Imag}{\operatorname{Im}}

\newcommand{\eps}{\varepsilon}
\newcommand{\Mp}{\mathcal{M}_{+}}
\newcommand{\Err}{\operatorname{Err}}
\hypersetup{pdftitle={Critical-norm scattering for the three-dimensional defocusing intercritical nonlinear Schrodinger equation},pdfauthor={Xuan Liu, Chengbin Xu},pdfsubject={Critical-norm scattering, concentration compactness, and frequency-localized interaction Morawetz estimates}}
\title{\bfseries Nonradial Critical-Norm Scattering for the
	3D Defocusing Intercritical NLS}
\author{Xuan Liu and Chengbin Xu}
\date{}
\begin{document}
	\maketitle
	\vspace{-18pt}
	
	\begin{abstract}
		For the three-dimensional defocusing nonlinear Schr\"odinger
		equation $(\ii\partial_t+\Delta)u=|u|^pu$ with
		$s_c=3/2-2/p\in(3/4,1)$, we prove that every maximal-lifespan
		solution with a uniformly bounded $\dot H^{s_c}$ norm is
		global and scatters in both time directions.
		Our result extends Murphy's scattering theorem~\cite{MurphyRadial}
		from radial to general initial data.
	\end{abstract}
	

	\section{Introduction}
	
	We consider the Cauchy problem for the three-dimensional defocusing
	intercritical nonlinear Schr\"odinger equation on $I_{\max}\times\R^3$,
	\begin{equation}\label{eq:nls}
		\left\{\begin{aligned}
			&\ii\partial_tu+\Delta u = |u|^pu,\\
			&u(0,x) = u_0(x),
		\end{aligned}\right.
	\end{equation}
	with initial data $u_0\in\Hs{s_c}(\R^3)$, where
	$s_c=3/2-2/p\in(0,1)$.
The scaling $u(t,x)\mapsto\lambda^{2/p}u(\lambda^2t,\lambda x)$
leaves \eqref{eq:nls} invariant and preserves the $\Hs{s_c}$ norm
of the initial data. Thus, $s_c$ is the scaling-critical Sobolev
exponent.  

	To state our main result precisely, we recall the definitions of
strong solutions, blowup, and scattering.
	\begin{definition}[Solution] 
		Let $0\in\subset\R$ be a nonempty time interval.
		A function $u:I\times\R^3\to\C$ is called a solution to
		\eqref{eq:nls} if  $u\in C_t\dot H_x^{s_c}(J\times\R^3)
		\cap L_{t,x}^{5p/2}(J\times\R^3)$ 
		for every compact interval $J\subset I$ and satisfies the Duhamel formula
		\[
		u(t)=e^{\ii t\Delta}u_0-\ii\int_0^t e^{\ii(t-\tau)\Delta}|u(\tau)|^pu(\tau)\dd\tau
		\]
		for all $t\in I$.
		We call $I$ the lifespan of $u$. The solution is said to be
		\emph{maximal-lifespan} if it cannot be extended to a larger
		interval and \emph{global} if $I=\R$.
	\end{definition}
	
\begin{definition}[Blowup and scattering]\label{def:blowup}
	Let $u:I\times\R^3\to\C$ be a maximal-lifespan solution to \eqref{eq:nls}.
	For any interval $J\subset I$, we define the \emph{scattering size}
	of $u$ on $J$ by
	\[
	S_J(u):=\int_J\int_{\R^3}|u(t,x)|^{5p/2}\dd x\dd t.
	\]
	We say that $u$ \emph{blows up forward in time} if
	$S_{[t_0,\sup I)}(u)=\infty$ for some $t_0\in I$.
	We say that $u$ \emph{scatters forward in time} if
	$\sup I=\infty$ and there exists $u_+\in\Hs{s_c}(\R^3)$ such that
	\begin{equation}\label{eq:scattering-definition}
		\lim_{t\to\infty}\norm{u(t)-e^{\ii t\Delta}u_+}{\Hs{s_c}(\R^3)}=0.
	\end{equation}
	Blowup and scattering backward in time are defined analogously.
\end{definition}

	Applying Strichartz
	estimates  and the contraction mapping principle, Murphy \cite{Murphy} obtained the following  local theory for \eqref{eq:nls}
	at critical regularity. 
	\begin{theorem}[Local well-posedness {\cite[Theorem~1.4]{Murphy}}]\label{thm:lwp}
		Let $\frac34<s_c<1$. For any $t_0\in\R$ and $u_0\in\Hs{s_c}(\R^3)$,
		there exists a unique maximal-lifespan solution
		$u:I_{\max}\times\R^3\to\C$ to \eqref{eq:nls} with $u(t_0)=u_0$.
		The lifespan $I_{\max}$ is an open interval containing $t_0$.
		Moreover, $u$ has the following properties.
		\begin{itemize}
			\item \emph{Blowup criterion.}
			If $I_{\max}$ has a finite endpoint, then $u$ blows up in
			the corresponding time direction in the sense of Definition~\ref{def:blowup}.
			
			\item \emph{Scattering and wave operators.}
			If $\sup I_{\max}=\infty$ and $S_{[t_0,\infty)}(u)<\infty$,
			then $u$ scatters forward in time. Conversely, for every
			$u_+\in\Hs{s_c}(\R^3)$, there exists a unique solution
			defined for all sufficiently large positive times that scatters
			to $u_+$. The analogous statements hold backward in time.
			
			\item \emph{Small-data scattering.}
			If $\norm{u_0}{\Hs{s_c}(\R^3)}$ is sufficiently small, then
			$u$ is global and scatters in both time directions, with
			$S_\R(u)\lesssim\norm{u_0}{\Hs{s_c}(\R^3)}^{5p/2}$.
		\end{itemize}
	\end{theorem}
	
For small initial data, Theorem~\ref{thm:lwp} gives a quantitative
bound on the scattering size in terms of the critical Sobolev norm
of the initial data. For large initial data, it is natural to ask
whether an \emph{a priori} bound on the critical Sobolev norm of
the solution suffices to control its scattering size. Motivated
by the work of Kenig and Merle~\cite{KMhalf}, Killip and Vi\c{s}an
formulated the following conjecture in arbitrary spatial dimension. 

\begin{conjecture}[{\cite[Conjecture~1.3]{KillipVisanSuper}}]
	\label{conj:critical-norm}
	Let $d\geq1$ and $p>0$ satisfy $s_c:=d/2-2/p\geq0$.
	Suppose that $u:I\times\R^d\to\C$ is a maximal-lifespan
	solution to the defocusing nonlinear Schr\"odinger equation
	$(\ii\partial_t+\Delta)u=|u|^pu$ satisfying
	\begin{equation}\label{eq:critical-bound}
		\norm{u}{L_t^\infty\dot H_x^{s_c}(I\times\R^d)}
		=\sup_{t\in I}\norm{u(t)}{\Hs{s_c}(\R^d)}
		\leq M<\infty.
	\end{equation}
	Then $u$ is global and scatters in both time directions.
	Moreover,
	\[
	\int_\R\int_{\R^d}|u(t,x)|^{p(d+2)/2}\dd x\dd t\leq C(M)
	\]
	for some finite nondecreasing function $C:[0,\infty)\to[0,\infty)$
	depending only on $d$ and $p$.
\end{conjecture}
	
In the mass-critical case $s_c=0$, conservation of mass provides
the required \emph{a priori} bound on the critical norm.
Global well-posedness and scattering for radial initial data
in dimensions $d\geq2$ were established in
\cite{KillipTaoVisanMass,KillipVisanZhangMass,TaoVisanZhangMass}
by adapting the concentration-compactness and rigidity method
of Kenig and Merle~\cite{KMcritical}.
Dodson~\cite{Dodson,DodsonMass1D,DodsonMass2D} subsequently
extended these results to arbitrary $L^2$ initial data
in all spatial dimensions.

	In the energy-critical case $s_c=1$, the corresponding
	\emph{a priori} bound follows from conservation of energy.
	The global well-posedness and scattering theory was developed
	for radial initial data by Bourgain, Grillakis, and
	Tao~\cite{Bourgain,GrillakisEnergy,TaoEnergyRadial}, 
	and for general initial data by
	Colliander--Keel--Staffilani--Takaoka--Tao,
	Ryckman--Vi\c{s}an, and Vi\c{s}an
	\cite{CKSTTcritical,RV,VisanEnergyHigher}.
	
In contrast to the mass- and energy-critical cases, neither
mass nor energy conservation directly provides the required
critical-norm bound in the intercritical regime $0<s_c<1$.
Kenig and Merle~\cite{KMhalf} first proved
Conjecture~\ref{conj:critical-norm} for $d=3$ and $s_c=\frac12$
using concentration compactness and the Lin--Strauss Morawetz
inequality. Murphy extended this result to higher
dimensions~\cite{MurphyHalfHigh} and also established the
conjecture for general initial data in the following
ranges~\cite{Murphy}:
\[
\begin{cases}
	\frac12\leq s_c\leq\frac34, & d=3,\\
	\frac12\leq s_c<1, & d=4,\\
	\frac12<s_c<1, & d=5.
\end{cases}
\]
	See also Xie and Fang~\cite{XieFang} for related results
	in the intercritical regime.
	For radial initial data, Murphy~\cite{MurphyRadial} further
	proved the conjecture in three dimensions for
	$s_c\in(0,\frac12)\cup(\frac34,1)$.
	
For $0<s_c<\frac12$, Gao, Miao, and Yang~\cite{GaoMiaoYang}
extended Murphy's radial result to dimensions $d\geq4$.
For general initial data, Gao and Zhao~\cite{GaoZhao}
established the conjecture for $d\geq5$ and $\frac12<s_c<1$.
At $s_c=\frac12$, Yu~\cite{Yu2D} settled the remaining
two-dimensional case, thereby completing the proof of the
conjecture at this regularity in all dimensions $d\geq2$.
	
	In the energy-supercritical regime $s_c>1$,
	Conjecture~\ref{conj:critical-norm} has also been established
	in various dimensions and parameter ranges; see
	\cite{DodsonMiaoMurphyZhengSuper,KillipVisanSuper,
		LiLiSuper,LiuSuper2026,LuZhengSuper,MiaoMurphyZhengSuper,
		MurphyRadial,ZhaoSuper} and the references therein.
	
	We now return to the three-dimensional problem \eqref{eq:nls}.
	Our main result addresses the range
	\begin{equation}\label{eq:range}
		\frac83<p<4,\qquad
		s_c=\frac32-\frac2p\in\left(\frac34,1\right).
	\end{equation}
	In this range, the following theorem removes the radial symmetry assumption
	on the initial data in  \cite{MurphyRadial}.

	\begin{theorem}\label{thm:main}
		Assume \eqref{eq:range}, and let
		$u:I_{\max}\times\R^3\to\C$ be a maximal-lifespan strong solution
		to \eqref{eq:nls}. If $u$ satisfies \eqref{eq:critical-bound} on
		$I_{\max}$, then $I_{\max}=\R$ and $u$ scatters in both time directions
		in the sense of \eqref{eq:scattering-definition}.
		Furthermore, there is a finite nondecreasing function
		$C_{s_c}:[0,\infty)\to[0,\infty)$ such that
		\[
		\int_\R\int_{\R^3}|u(t,x)|^{5p/2}\dd x\dd t\leq C_{s_c}(M).
		\]
	\end{theorem}
	
	\subsection{Outline of the proof}
	We follow the concentration-compactness and rigidity strategy of
	Kenig and Merle \cite{KMcritical}, in the form developed by Murphy \cite{Murphy} for
	the intercritical equation. We begin by recalling the definition of
	almost periodicity modulo symmetries.
	
	\begin{definition}[Almost periodic solutions]
		Let $s_c>0$. A solution $u:I\times\R^3\to\C$ to \eqref{eq:nls}
		is called \emph{almost periodic modulo symmetries} if it satisfies
		\eqref{eq:critical-bound} for some $M>0$ and there exist functions
		$x:I\to\R^3$, $N:I\to(0,\infty)$,
		and $C:(0,\infty)\to(0,\infty)$ such that, for every $t\in I$
		and $\eta>0$,
		\[
		\int_{|x-x(t)|>C(\eta)/N(t)}
		\bigl||\nabla|^{s_c}u(t,x)\bigr|^2\dd x
		+\int_{|\xi|>C(\eta)N(t)}
		|\xi|^{2s_c}|\widehat u(t,\xi)|^2\dd\xi<\eta.
		\]
		We call $N(t)$ the \emph{frequency scale function}, $x(t)$ the
		\emph{spatial center}, and $C(\eta)$ the \emph{compactness modulus}.
	\end{definition}
	
	\begin{remark}
		By the Arzelà–Ascoli compactness theorem,
		the above definition is equivalent to the
		precompactness of the normalized orbit
		\begin{equation}\label{eq:compact-orbit}
			\mathcal K=\left\{N(t)^{s_c-3/2}
			u\!\left(t,x(t)+\frac{\cdot}{N(t)}\right)\,:\,t\in I\right\}
		\end{equation}
		in $\Hs{s_c}(\R^3)$.
	\end{remark}
	If Theorem~\ref{thm:main} fails, Theorem~\ref{thm:blowup-scenarios} below
	yields an almost periodic solution that blows up forward on $[0,\infty)$ 
	 and satisfies
	$N(t)\geq1$.  We record three properties
	of this solution. The first follows from the lower bound on $N(t)$ and
	the precompactness of the normalized orbit~\eqref{eq:compact-orbit}.
	\begin{lemma}\label{lem:smallness}
		For every $\eps>0$, there exists $N_0=N_0(\eps,u)>0$ such that,
		for every $0<N\leq N_0$,
		\begin{equation}\label{eq:smallness}
			\norm{|\nabla|^{s_c}u_{\leq N}}{L_t^\infty L_x^2([0,\infty))}
			+N^{s_c}\norm{u_{>N}}{L_t^\infty L_x^2([0,\infty))}\leq\eps.
		\end{equation}
	\end{lemma}
	The next lemma follows from \cite[Lemma~8.2]{Murphy} and H\"older's inequality.
	
	\begin{lemma}\label{lem:concentration}
		There exist constants $R_0,c_0,N_1>0$, depending on $u$, such that,
		for every $t\geq0$ and $0<N\leq N_1$,
		\begin{equation}\label{eq:quartic-concentration}
			\int_{|x-x(t)|\leq R_0/N(t)}|u_{>N}(t,x)|^4\dd x
			\geq c_0N(t)^{3-4s_c}.
		\end{equation}
		Consequently, for every $T>0$ and $0<N\leq N_1$,
		\begin{equation}\label{eq:K-vs-quartic}
			\int_0^T N(t)^{3-4s_c}\dd t
			\lau\int_0^T\norm{u_{>N}(t)}4^4\dd t.
		\end{equation}
	\end{lemma}
	
	We also use the forward no-waste Duhamel formula from 
	\cite[Proposition~1.14]{Murphy}.
	
	\begin{lemma}
		For every $t\geq0$,
		\begin{equation}\label{eq:no-waste}
			u(t)=\ii\,\lim_{T\to\infty}
			\int_t^T e^{\ii(t-\tau)\Delta}\bigl(|u(\tau)|^p u(\tau)\bigr)\dd\tau
			\quad\text{weakly in }\Hs{s_c}.
		\end{equation}
	\end{lemma}
	
	Using the linear profile decomposition in $\Hs{s_c}$ and the
	stability theorem, Murphy showed that the failure of
	Conjecture~\ref{conj:critical-norm} in three dimensions for
	$1/2\leq s_c<1$ implies the existence of an almost periodic
	blowup solution. A further rescaling argument yields the
	following dichotomy.
	
	\begin{theorem}[{\cite[Theorem~1.13 and Lemmas~1.9, 1.11]{Murphy}}]
		\label{thm:blowup-scenarios}
		Suppose that Conjecture~\ref{conj:critical-norm} fails in three
		dimensions for some $1/2\leq s_c<1$. Then there exists an
		almost periodic solution
		$u:[0,T_{\max})\times\R^3\to\C$ to \eqref{eq:nls}
		that blows up forward in time.
		Moreover, its frequency scale $N(t)$ satisfies one of the following
		alternatives.
		\begin{enumerate}
			\renewcommand{\labelenumi}{\textup{(\roman{enumi})}}
			\item The rapid frequency-cascade scenario: 
			$\int_0^{T_{\max}} N(t)^{3-4s_c}\dd t<\infty$.
			\item The quasi-soliton scenario: 
			$\int_0^{T_{\max}} N(t)^{3-4s_c}\dd t=\infty$.
		\end{enumerate}
		In either case, the forward lifespan admits a partition
		$[0,T_{\max})=\bigcup_k J_k$ into characteristic intervals such that
		\begin{equation}\label{eq:characteristic-intervals}
			N(t)\equiv N_k\geq1\quad(t\in J_k),\qquad
			|J_k|\sim_u N_k^{-2},\qquad
			\norm{|\nabla|^{s_c}u}{L_t^2L_x^6(J_k)}\lau1.
		\end{equation}
	\end{theorem}
	
	To exclude the two blowup scenarios in Theorem~\ref{thm:blowup-scenarios},
	Murphy established the following long-time Strichartz estimate
	by adapting the argument in \cite{Dodson} to the sub-critical setting.
	
	\begin{lemma}[Long-time Strichartz estimate {\cite[Proposition~5.1]{Murphy}}]
		\label{lem:long-time-Strichartz}
		Let $1/2\leq s_c<1$ and let
		$u:[0,T_{\max})\times\R^3\to\C$ be an almost periodic
		solution with characteristic intervals as in
		\eqref{eq:characteristic-intervals}.
		If $I\subset[0,T_{\max})$ is a compact union of consecutive
		characteristic intervals, then for every $N>0$, we have
		\[
		\norm{|\nabla|^{s_c}u_{\leq N}}{L_t^2L_x^6(I)}
		\lau 1+N^{2s_c-1/2}\biggl(\int_I N(t)^{3-4s_c}\dd t\biggr)^{1/2}.
		\]
	\end{lemma}
	For $1/2\leq s_c<1$, Murphy~\cite[Theorem~6.1]{Murphy}
	used the preceding long-time Strichartz estimate to establish additional
	regularity for the solution and thereby rule out the rapid frequency-cascade scenario.
	
For $1/2\leq s_c\leq3/4$, Murphy~\cite[Theorem~8.1]{Murphy}
also ruled out the quasi-soliton scenario using a
frequency-localized interaction Morawetz estimate.

To prove Theorem~\ref{thm:main}, it therefore suffices to
exclude the quasi-soliton scenario for $3/4<s_c<1$.
In this range, $N(t)\geq1$ implies $N(t)^{3-4s_c}\leq1$,
so the divergence of $\int_0^{T_{\max}}N(t)^{3-4s_c}\dd t$
forces $T_{\max}=\infty$.
This yields the following reduction.

	\begin{proposition}
		\label{prop:reduction}
		If Theorem~\ref{thm:main} fails, there exists an almost periodic
		solution as in Theorem~\ref{thm:blowup-scenarios} with $T_{\max}=\infty$ and
		\begin{equation}\label{eq:K-infinite}
			\int_0^\infty N(t)^{3-4s_c}\dd t=\infty.
		\end{equation}
	\end{proposition}

	The main difficulty in extending Murphy's nonradial result to
	$\frac34<s_c<1$ lies in controlling the frequency-localization
	errors in the interaction Morawetz inequality. In particular,
	Murphy~\cite[Remark~7.4]{Murphy} identified an error term of the form
	\[
	N^{1-2s_c}\bigl\||u_{\geq N}|^{p+1}u_{\leq N}\bigr\|_{L_{t,x}^1}.
	\]
	When $d=3$ and $s_c>\frac34$, this term contains too many
	high-frequency factors to be adequately controlled by the
	long-time Strichartz estimate in
	Lemma~\ref{lem:long-time-Strichartz}.
	
	To overcome this difficulty, we adapt the low-frequency estimates
	and the coupled Morawetz argument of Su and Zhao~\cite{SZ}
	to the intercritical setting. Writing $F(z):=|z|^pz$,
	we first establish a uniform $L_x^4$ bound for $u$ and then
	use the no-waste Duhamel formula~\eqref{eq:no-waste} to obtain the
	low-frequency bound (see~\eqref{eq:low-rprime} below)
	\[
	\norm{u_{\leq N}(t)}{L_x^{3/(1-s_c)}}
	\lesssim_{s_c}N^{2s_c-1}
	\Mp\bigl(\norm{F(u)}{L_x^{3/(s_c+2)}}\bigr)(t).
	\]
	Combinbing this estimate with H\"older's inequality, we obtain 
	\begin{align}
			N^{1-2s_c}\bigl\||u_{\geq N}|^{p+1}u_{\leq N}\bigr\|_{L_{t,x}^1} &\lesssim N ^{1-2s_c} \|F(u_{>N})\|_{L_x^{3/(s_c+2)}} \|u_{\le N}(t)\|_{L_x^{3/(1-s_c)}}\notag\\
			&\lesssim [	\Mp\bigl(\norm{F(u)}{L_x^{3/(s_c+2)}}\bigr)(t)]^2. \notag
	\end{align}
The appearance of the maximal function on the right-hand side
motivates us to couple the frequency-localized interaction
Morawetz inequality with the auxiliary nonlinear
estimate~\eqref{eq:main-proof-nonlinear}.

A further difficulty arises in controlling the errors involving
$P_{\leq N}F(u)$, since a direct estimate of the momentum
bracket would require control of a full derivative of $u_{>N}$,
which is unavailable at the critical regularity.
To avoid this derivative loss, we integrate by parts and use
the long-time Strichartz estimate to control
$\nabla\Delta^{-1}u_{>N}$. The terms involving derivatives
of the convolution kernels are handled by the fractional
momentum estimates in Proposition~\ref{prop:fields}.
It is at this stage that the restriction $s_c>\frac34$
enters through the homogeneous Sobolev product
estimate~\eqref{eq:product}.

Together, these bounds yield the frequency-localized interaction
Morawetz estimate~\eqref{E12121}. In the next subsection,
we show how to close the coupled estimates by means of
Lemma~\ref{lem:max-absorption} and thereby rule out the
quasi-soliton scenario.

\subsection{Proof of the main theorem}\label{subsec:main-proof}
	
	\begin{proof}[Proof of Theorem~\ref{thm:main}]
		We now prove Theorem~\ref{thm:main} assuming some estimates
		to be established in later sections.
		
		Suppose that Theorem~\ref{thm:main} fails. Proposition~\ref{prop:reduction}
		yields a forward-global almost periodic solution $u$ with
		$\int_0^\infty N(t)^{3-4s_c}\dd t=\infty$.
		By Proposition~\ref{prop:L4},
		$\norm{F(u)}{L_t^\infty L_x^{3/(s_c+2)}(0,\infty)}<\infty$.
		
		For each sufficiently small $0<\eps\leq1$, fix $N>0$ small enough
		that \eqref{eq:smallness} and \eqref{eq:quartic-concentration} hold
		and Proposition~\ref{prop:frequency-localized-Morawetz} applies.
		For every $T>0$, the auxiliary nonlinear estimate \eqref{eq:source-coupling}
		and the frequency-localized interaction Morawetz estimate
		\eqref{eq:high-frequency-morawetz} give, respectively,
		\begin{align}
			\norm{F(u)}{L_t^2L_x^{3/(s_c+2)}(0,T)}^2
			&\leq C_u\int_0^T\norm{u_{>N}(t)}4^4\dd t
			+C_{s_c}\eps^{2p}
			\left\|\Mp\!\left(\norm{F(u)}{L_x^{3/(s_c+2)}}\right)\right\|_{L_t^2(0,T)}^2,\label{eq:main-proof-nonlinear}\\
			\int_0^T\norm{u_{>N}(t)}4^4\dd t
			&\leq 2C_uN^{1-4s_c}
			+2C_u\eps^{1/(2s_c)}
			\left\|\Mp\!\left(\norm{F(u)}{L_x^{3/(s_c+2)}}\right)\right\|_{L_t^2(0,T)}^2.\label{E12121}
		\end{align}
		Substituting \eqref{E12121} into \eqref{eq:main-proof-nonlinear}  and using $2p>1/(2s_c)$, we obtain   for  $T>0$ 
		\begin{equation}
			\norm{F(u)}{L_t^2L_x^{3/(s_c+2)}(0,T)}^2
			\leq C_uN^{1-4s_c}
			+C_u\eps^{1/(2s_c)}
			\left\|\Mp\!\left(\norm{F(u)}{L_x^{3/(s_c+2)}}\right)\right\|_{L_t^2(0,T)}^2. \label{E1213}
		\end{equation}
		Here $C_u$ is independent of $\eps$, $N$, and $T$.
		We may therefore choose $\eps$ so that $C_u\eps^{1/(2s_c)}$ is below
		the threshold in Lemma~\ref{lem:max-absorption}. For the corresponding
		fixed $N$, that lemma yields
		\[
		\norm{F(u)}{L_t^2L_x^{3/(s_c+2)}(0,\infty)}^2
		+\left\|\Mp\!\left(\norm{F(u)}{L_x^{3/(s_c+2)}}\right)\right\|_{L_t^2(0,\infty)}^2
		\lau N^{1-4s_c}.
		\]
		Inserting this bound into \eqref{E12121} and letting $T\to\infty$,
		we conclude from the concentration bound \eqref{eq:K-vs-quartic} that
		\[
		\int_0^\infty N(t)^{3-4s_c}\dd t
		\lau\int_0^\infty\norm{u_{>N}(t)}4^4\dd t
		\lau N^{1-4s_c}<\infty.
		\]
		This contradicts \eqref{eq:K-infinite} and proves Theorem~\ref{thm:main}.
	\end{proof}
	
The remainder of the paper is devoted to establishing
the estimates used in the proof of Theorem~\ref{thm:main}. In Subsection~\ref{subsec:analytic-tools}, we prove the
maximal-function absorption  argument (Lemma~\ref{lem:max-absorption}).
We establish the uniform spatial bounds of
Proposition~\ref{prop:L4} in Subsection~\ref{subsec:frequency-recurrence}
and use them to derive the auxiliary nonlinear
estimate~\eqref{eq:main-proof-nonlinear} in
Subsection~\ref{subsec:source-coupling}.
Finally, Section~\ref{s4} is devoted to the
frequency-localized interaction Morawetz estimate~\eqref{E12121},
whose proof is completed in Subsection~\ref{subsec:morawetz-completion}.
	\section{Preliminaries}
 
	\subsection{Notation}
	We write $X\lesssim Y$ if $X\leq CY$ for some constant $C>0$
	independent of the relevant parameters. We write $X\lesssim_u Y$
	when the constant may depend on $u$, and $X\sim Y$ when both
	$X\lesssim Y$ and $Y\lesssim X$ hold.  On $\R\times\R^d$, we write $L_t^qL_x^r$ for the space with norm
	\[
	\|u\|_{L_t^qL_x^r}:=\biggl(\int_{\R}\Bigl(\int_{\R^d}|u(t,x)|^r\dd x\Bigr)^{q/r}\dd t\biggr)^{1/q},
	\]
	with the usual modifications when $q$ or $r$ are equal to infinity, or when the time integral is restricted to an interval $I$. When $q = r$ we abbreviate $L_t^q L_x^q$ as $L_{t,x}^q$. 
	
	For $f\in\mathcal S(\R^3)$, we define the Fourier transform by
	$\widehat f(\xi)=(\mathcal F f)(\xi)=(2\pi)^{-3/2}\int_{\R^3}e^{-\ii x\cdot\xi}f(x)\dd x$.
	With this convention, $\mathcal F$ extends to a unitary operator on $L^2(\R^3)$.
	For $\sigma\in\R$, the operator $|\nabla|^\sigma$ denotes the
	Fourier multiplier with symbol $|\xi|^\sigma$. We use
	$\dot H^\sigma(\R^3)$ for the homogeneous Sobolev space with norm
	$\norm f{\dot H^\sigma}=\norm{|\nabla|^\sigma f}{L_x^2}$. 
	For $\sigma>0$, we write
	$H^\sigma(\R^3)=L^2(\R^3)\cap\dot H^\sigma(\R^3)$,
	equipped with its usual norm.
	
	We use the following Littlewood--Paley projections.
	Let $\chi\in C_c^\infty(\R^3)$ be a radial cutoff with
	$0\leq\chi\leq1$, equal to one on the unit ball and zero outside
	the ball of radius two. For $N>0$, define
	$\widehat{P_{\leq N}\phi}(\xi)=\chi(\xi/N)\widehat\phi(\xi)$, $P_{>N}=1-P_{\leq N}$, and $P_N=P_{\leq N}-P_{\leq N/2}$.
	We write $u_{\leq N}=P_{\leq N}u$ and $u_{>N}=P_{>N}u$ for $N>0$,
	and $u_L=P_Lu$ for dyadic $L\in2^\Z$. Unless otherwise specified,
	frequency sums and suprema run over $2^\Z$.
	
	\subsection{Some useful estimates}\label{subsec:analytic-tools}
	
	We begin with the frequency-localized dispersive estimates used in
	Subsections~\ref{subsec:frequency-recurrence} and~\ref{subsec:low-gain}.
	
	\begin{lemma}
		Let $\frac34<s_c<1$. For every $t>0$ and $N\in2^\Z$,
		\begin{align}
			\norm{e^{-\ii t\Delta}P_N}{L^{3/(s_c+2)}\to L^{3/(1-s_c)}}
			&\la_{s_c}\min\{N^{2s_c+1},t^{-s_c-1/2}\},
			\label{eq:dispersive-r}\\
			\norm{e^{-\ii t\Delta}P_N}{L^{3/(s_c+2)}\to L^\infty}
			&\la_{s_c}N^{1-s_c}\min\{N^{2s_c+1},t^{-s_c-1/2}\}.
			\label{eq:dispersive-infty}
		\end{align}
		Moreover, the $L^1(0,\infty)$ norms of the right-hand sides of \eqref{eq:dispersive-r} and \eqref{eq:dispersive-infty} are bounded
		by $C_{s_c}N^{2s_c-1}$ and $C_{s_c}N^{s_c}$, respectively.
	\end{lemma}
	
	\begin{remark}
		For the corresponding estimates at $s_c=1$, see \cite[Section~3.1]{SZ}.
		The same argument yields \eqref{eq:dispersive-r} and \eqref{eq:dispersive-infty}
		for $\frac34<s_c<1$.
	\end{remark}
	
	We will use the following refined Sobolev inequality in
	Section~\ref{sec:recurrence} to obtain spatial $L^4$ bounds.
	
	\begin{lemma}[\cite{GMO}]
		Let $0<\sigma<3/2$ and $\phi\in\Hs{\sigma}(\R^3)$.
		If $\sup_{N\in2^\Z}N^{-\sigma}\norm{P_N\phi}{L^\infty}<\infty$,
		then  
		\begin{equation}\label{eq:refined-sobolev}
			\norm\phi{L^4}^2\la_\sigma\norm{|\nabla|^\sigma\phi}{L^2}
			\sup_{N\in2^\Z}N^{-\sigma}\norm{P_N\phi}{L^\infty}.
		\end{equation}
	\end{lemma}
	
	In the proof of Proposition~\ref{prop:fields}, we will use the following
	homogeneous Sobolev product estimate  to control the momentum products.
	
	\begin{lemma}[{\cite[Section~2.6]{BCD}, \cite{Bony,Taylor}}]\label{lem:product}
		Let $\alpha,\beta\in\R$ satisfy $\alpha,\beta<3/2$ and
		$\alpha+\beta>0$.  Then 
		\begin{equation}\label{eq:product}
			\norm{fg}{\Hs{\alpha+\beta-3/2}}
			\la_{\alpha,\beta}\norm f{\Hs\alpha}\norm g{\Hs\beta}.
		\end{equation}
	\end{lemma}
	
	For $g\in L^1_{\mathrm{loc}}([0,\infty))$, define the forward maximal function by
	$\Mp g(t):=\sup_{h>0}h^{-1}\int_t^{t+h}|g(\tau)|\dd\tau$ for $t\geq0$.
	We record three properties of $\Mp$ used in the subsequent estimates
	and in Lemma \ref{lem:max-absorption} below. 
	\begin{itemize}
		\item \emph{$L^2$ boundedness.} By the Hardy--Littlewood maximal theorem,
		for every $g\in L^2(0,\infty)$,
		\begin{equation}\label{eq:forward-maximal-L2}
			\norm{\Mp g}{L^2(0,\infty)}\leq C\norm g{L^2(0,\infty)}.
		\end{equation}
		\item \emph{Pointwise bounds.} If $g\in L^\infty(0,\infty)$, then
		for almost every $t>0$,
		$|g(t)|\leq\Mp g(t)\leq\norm g{L^\infty(0,\infty)}$.
		\item \emph{Decreasing kernels.} If $k\in L^1(0,\infty)$ is
		nonnegative and nonincreasing, then for every $t\geq0$,
		\begin{equation}\label{eq:decreasing-kernel}
			\int_0^\infty k(\tau)|g(t+\tau)|\dd\tau
			\leq\norm k{L^1(0,\infty)}\Mp g(t).
		\end{equation}
		Indeed, for $k=\mathbf1_{(0,a)}$ with $a>0$, the definition of $\Mp$ gives
		$\int_0^a |g(t+\tau)|\dd\tau\leq a\Mp g(t)$.
		By linearity, the estimate holds for finite nonnegative linear
		combinations of these indicators. Every nonnegative, nonincreasing
		$k\in L^1(0,\infty)$ can be approximated from below almost everywhere
		by an increasing sequence of such combinations. By monotone convergence,
		this yields \eqref{eq:decreasing-kernel}.
	\end{itemize}

	In  (\ref{E1213}), the global $L^2$ integrability
	needed to apply \eqref{eq:forward-maximal-L2} is not known a priori.
	The following lemma provides the required absorption argument.
	
	\begin{lemma}[Maximal-function absorption]\label{lem:max-absorption}
		Let $f:[0,\infty)\to[0,\infty)$ be bounded and measurable. Suppose there exist $C_0<\infty$ and sufficiently small $\delta>0$ such that, for every $T>0$,
		\begin{equation}	
			\int_0^T f(t)^2\dd t\leq C_0+\delta\int_0^T[\Mp f(t)]^2\dd t.\label{eq:max-absorption-hypothesis}
		\end{equation}
		Then
		$\int_0^\infty f(t)^2\dd t\leq2C_0$ and $\int_0^\infty[\Mp f(t)]^2\dd t\la C_0$.
	\end{lemma}
	\begin{proof}
	Fix $T>0$. We  first claim that, for every $t\in[0,T]$,
	\begin{equation}\label{eq:maximal-pointwise}
		[\Mp f(t)]^2
		\leq [\Mp(f\mathbf1_{[0,2T]})(t)]^2
		+2\sup_{S\geq T}\frac1S\int_0^S f(\tau)^2\dd\tau.
	\end{equation}
	Indeed, if $0<h<T$, then $[t,t+h]\subset[0,2T]$
	and hence
	\[
	\frac1h\int_t^{t+h}f(\tau)\dd\tau
	=\frac1h\int_t^{t+h}
	f(\tau)\mathbf1_{[0,2T]}(\tau)\dd\tau
	\leq\Mp(f\mathbf1_{[0,2T]})(t).
	\]
	On the other hand, if $h\geq T$, then by H\"older's
	inequality and the fact that $t\leq T\leq h$, we obtain
\[
\left(\frac1h\int_t^{t+h}f(\tau)\dd\tau\right)^2
\leq\frac{t+h}{h}\frac1{t+h}\int_0^{t+h}f(\tau)^2\dd\tau
\leq2\sup_{S\geq T}\frac1S\int_0^S f(\tau)^2\dd\tau,
\]
	Taking the supremum over $h>0$ yields
	\eqref{eq:maximal-pointwise}.
	
Integrating \eqref{eq:maximal-pointwise} over $[0,T]$
and applying the Hardy--Littlewood maximal theorem \eqref{eq:forward-maximal-L2},
we obtain, 
		\begin{equation}\label{eq:max-absorption-local}
			\int_0^T[\Mp f(t)]^2\dd t
			\leq C\int_0^{2T}f(t)^2\dd t+2T\sup_{S\geq T}\frac1S\int_0^S f(t)^2\dd t
			\leq C_1T\sup_{S\geq T}\frac1S\int_0^S f(t)^2\dd t.
		\end{equation}
	Substituting \eqref{eq:max-absorption-local} into
	\eqref{eq:max-absorption-hypothesis} and dividing by $T$,
	we obtain
	\[
	\frac1T\int_0^T f(t)^2\dd t
	\leq\frac{C_0}{T}
	+\delta C_1\sup_{S\geq T}\frac1S\int_0^S f(t)^2\dd t.
	\]
	Since the right-hand side is nonincreasing in $T$,
	it follows that
	\[
	\sup_{S\geq T}\frac1S\int_0^S f(t)^2\dd t
	\leq\frac{C_0}{T}
	+\delta C_1\sup_{S\geq T}\frac1S\int_0^S f(t)^2\dd t.
	\]
	Since $f\in L^\infty(0,\infty)$, the supremum above is finite.
	Thus, for $\delta>0$ sufficiently small, we obtain
	$\sup_{S\geq T}S^{-1}\int_0^S f(t)^2\dd t\leq 2C_0/T$.
	Together with \eqref{eq:max-absorption-local}, this yields
	$\int_0^T f(t)^2\dd t\leq 2C_0$ and
	$\int_0^T[\Mp f(t)]^2\dd t\lesssim C_0$
	uniformly in $T>0$.
	The desired estimates follow by letting $T\to\infty$.
	\end{proof}

	\section{An auxiliary nonlinear estimate}
	\label{sec:recurrence}
	
	In the rest of the paper, we assume that $u$ is the almost periodic
	solution  in Proposition~\ref{prop:reduction}, with
	$\frac34<s_c<1$. 
	
	The main purpose of this section is to establish the following
	nonlinear estimate.
	
	\begin{proposition}\label{prop:source-coupling}
		Let $0<\eps\leq1$ and choose $N>0$ so that \eqref{eq:smallness} holds.
		Then, for every $T>0$,
		\begin{equation}\label{eq:source-coupling}
			\norm{F(u)}{L_t^2L_x^{3/(s_c+2)}(0,T)}^2
			\leq C_u\norm{u_{>N}}{L_{t,x}^4(0,T)}^4
			+C_{s_c}\eps^{2p}
			\left\|\Mp\!\left(\norm{F(u)}{L_x^{3/(s_c+2)}}\right)\right\|_{L_t^2(0,T)}^2,
		\end{equation}
		where the constants $C_u$ and $C_{s_c}$ are independent of
		$\eps$, $N$, and $T$.
	\end{proposition}

	To prove Proposition~\ref{prop:source-coupling}, we first establish
	uniform spatial integrability for $u$ and $F(u)$ in
	Subsection~\ref{subsec:frequency-recurrence}. These bounds enable us
	to derive low-frequency estimates from the no-waste Duhamel formula
	in Subsection~\ref{subsec:low-gain}. Finally, in
	Subsection~\ref{subsec:source-coupling}, we combine these estimates
	to complete the proof of Proposition~\ref{prop:source-coupling}.
	
	\subsection{Uniform spatial integrability}\label{subsec:frequency-recurrence}

	\begin{proposition}[Uniform spatial integrability]\label{prop:L4}
		The solution $u$ satisfies the frequency bound
		\begin{equation}\label{eq:besov-uniform}
			\sup_{N\in2^\Z}N^{-s_c}\norm{u_N}{L_{t,x}^\infty}<\infty.
		\end{equation}
		Moreover, we have  $\norm u{L_t^\infty L_x^4([0,\infty))}
		+\norm{F(u)}{L_t^\infty L_x^{3/(s_c+2)}([0,\infty))}<\infty$.
	\end{proposition}
	
	The proof relies on the following recurrence for $N^{-s_c}\norm{u_N}{L_{t,x}^\infty}$.
	\begin{lemma}\label{lem:recurrence}
		Let $\eta>0$ and choose $N_0\in(0,1)$ such that
		$\norm{|\nabla|^{s_c}u_{\leq N_0}}{L_t^\infty L_x^2([0,\infty))}\leq\eta$.
		There are fixed constants $c_1,C_1>0$ such that, for every $N\in2^\Z$,
		\begin{equation}\label{eq:recurrence}
			N^{-s_c}\norm{u_N}{L_{t,x}^\infty}\leq C_{u,N_0}+C_{s_c}\eta^p
			\biggl[\sup_{M\geq c_1N}M^{-s_c}\norm{u_M}{L_{t,x}^\infty}
			+\sum_{M\leq C_1N}(M/N)^{s_c}M^{-s_c}\norm{u_M}{L_{t,x}^\infty}\biggr].
		\end{equation}
	\end{lemma}
	
	\begin{proof}
			By Bernstein's inequality,
			$\norm{P_Mf}\infty\la M^{3/2-s_c}\norm f{\Hs{s_c}}$.
			Thus, by \eqref{eq:critical-bound},
			\begin{equation}\label{eq:crude-frequency}
				M^{-s_c}\norm{u_M}{L_{t,x}^\infty}
				\la M^{3/2-2s_c}\norm{|\nabla|^{s_c}u}{L_t^\infty L_x^2}
				\lau M^{3/2-2s_c}.
			\end{equation}
			Since $3/2-2s_c<0<3/2-s_c$, both frequency terms on
			the right-hand side of \eqref{eq:recurrence} are finite
			for each fixed $N>0$.
			
			 Next, applying $P_N$ to \eqref{eq:no-waste}
			and changing variables, we obtain
			\[
			u_N(t,x)=\ii\lim_{R\to\infty}
			\int_0^R e^{-\ii\tau\Delta}P_NF(u(t+\tau))(x)\dd\tau.
			\]
			Let $\widetilde P_N=P_{\leq4N}-P_{\leq N/4}$, so that
			$\widetilde P_NP_N=P_N$. Since \eqref{eq:dispersive-infty}
			also holds with $P_N$ replaced by $\widetilde P_N$, we obtain
			\begin{align}
				N^{-s_c}\norm{u_N}{L_{t,x}^\infty}
				&\la_{s_c}N^{1-2s_c}
				\norm{P_NF(u)}{L_t^\infty L_x^{3/(s_c+2)}}
				\int_0^\infty\min\{N^{2s_c+1},\tau^{-s_c-1/2}\}\dd\tau
				\notag\\
				&\la_{s_c}\norm{P_NF(u)}{L_t^\infty L_x^{3/(s_c+2)}}.
				\label{eq:recurrence-reduction}
			\end{align}
			
			It remains to estimate $P_NF(u)$. To this end, fix a
			sufficiently small constant $c>0$ and write
			$F(u)=F_1+F_2+F_3$, where $F_1:=F(u)-F(u_{\leq N_0})$,
		$F_2:=F(u_{\leq N_0})-F(P_{\leq cN}u_{\leq N_0})$, and
		$F_3:=F(P_{\leq cN}u_{\leq N_0})$.  
		
		\medskip
		\noindent\textbf{\boldmath Estimate of $F_1$.}
		Since $|F(u+v)-F(u)|\lesssim_p(|u|^p+|v|^p)|v|$ and
		$p=4/(3-2s_c)$, H\"older's inequality gives
		\begin{align}
			\norm{F_1}{L_t^\infty L_x^{3/(s_c+2)}}
			&\la_p\norm{|u_{\leq N_0}|^pu_{>N_0}}{L_t^\infty L_x^{3/(s_c+2)}}
			+\norm{|u_{>N_0}|^{p+1}}{L_t^\infty L_x^{3/(s_c+2)}}\notag\\
			&\la_p\norm{u_{>N_0}}{L_t^\infty L_x^{3/s_c}}
			\left(\norm{u}{L_t^\infty L_x^{6/(3-2s_c)}}
			+\norm{u_{\leq N_0}}{L_t^\infty L_x^{6/(3-2s_c)}}\right)^p \notag\\
			&\la_p N_0^{\frac{3}{2}-2s_c}  \||\nabla|^{s_c}u_{>N_0}\|_{L_t^{\infty }L_x^{2}} \||\nabla|^{s_c}u\|_{L_t^{\infty }L_x^{2}}^p\la_p C_{u,N_0},\label{eq:fixed-high-source}
		\end{align}
	where we also used the embedding  
		$\Hs{s_c}\hookrightarrow L^{3/(3-2s_c)}$. 
		
		\medskip
		\noindent\textbf{\boldmath Estimate of $F_2$.}
		Write $u_{\leq N_0}=P_{\leq cN}u_{\leq N_0}+P_{>cN}u_{\leq N_0}$.
		 By the refined Sobolev inequality~\eqref{eq:refined-sobolev} and the compactness in  \eqref{eq:compact-orbit},  we  have 
		\begin{align*}
			\norm{P_{>cN}u_{\leq N_0}}{L_t^\infty L_x^4}^2
			&\la_{s_c}\norm{|\nabla|^{s_c}P_{>cN}u_{\leq N_0}}{L_t^\infty L_x^2}
			\,\sup_M M^{-s_c}\norm{P_M P_{>cN}u_{\leq N_0}}{L_{t,x}^\infty}\\*
			&\la_{s_c}\eta\sup_{M\geq c_1N}M^{-s_c}\norm{u_M}{L_{t,x}^\infty}.
		\end{align*}
		Then using  H\"older's inequality,  the above 
		bound, and the compactness in  \eqref{eq:compact-orbit},  we obtain
		\begin{align}
			\norm{F_2}{L_t^\infty L_x^{3/(s_c+2)}}
			&\la_p \norm{P_{>cN}u_{\leq N_0}}{L_t^\infty L_x^4}^2
			\,\norm{P_{>cN}u_{\leq N_0}}{L_t^\infty L_x^{6/(3-2s_c)}}^{p-1}\notag\\
			&\quad+\norm{P_{>cN}u_{\leq N_0}}{L_t^\infty L_x^2}
			\,\norm{P_{\leq cN}u_{\leq N_0}}{L_{t,x}^\infty}
			\,\norm{P_{\leq cN}u_{\leq N_0}}{L_t^\infty L_x^{6/(3-2s_c)}}^{p-1}\notag\\
			&\la_{s_c}\eta^{p-1}\left(\norm{P_{>cN}u_{\leq N_0}}{L_t^\infty L_x^4}^2
			+\norm{P_{>cN}u_{\leq N_0}}{L_t^\infty L_x^2}
			\,\norm{P_{\leq cN}u_{\leq N_0}}{L_{t,x}^\infty}\right)\notag\\
			&\la_{s_c}\eta^p\left[\sup_{M\geq c_1N}M^{-s_c}\norm{u_M}{L_{t,x}^\infty}
			+\sum_{M\leq C_1N}(M/N)^{s_c}M^{-s_c}\norm{u_M}{L_{t,x}^\infty}\right].
			\label{eq:low-nonlinear-diff}
		\end{align}

	\medskip
	\noindent\textbf{\boldmath Estimate of $P_NF_3$.}
	By Sobolev embedding, Bernstein's inequality, and the choice
	of $N_0$ in \eqref{eq:smallness}, we have
	\[
	\norm{P_{\leq cN}u_{\leq N_0}}{L_t^\infty L_x^{6/(3-2s_c)}}
	\la_{s_c}\eta,\qquad
	\norm{\nabla P_{\leq cN}u_{\leq N_0}}{L_t^\infty L_x^2}
	\la_{s_c}N^{1-s_c}\eta.
	\]
	Thus, by Bernstein's inequality, the chain rule, and
	H\"older's inequality, we obtain
	\begin{align}
		\norm{P_NF_3}{L_t^\infty L_x^{3/(s_c+2)}}
		&\la N^{-1}\norm{\nabla F_3}{L_t^\infty L_x^{3/(s_c+2)}}\notag\\
		&\la_p N^{-1}
		\norm{P_{\leq cN}u_{\leq N_0}}{L_t^\infty L_x^{6/(3-2s_c)}}^{p-1}
		\norm{P_{\leq cN}u_{\leq N_0}}{L_{t,x}^\infty}
		\norm{\nabla P_{\leq cN}u_{\leq N_0}}{L_t^\infty L_x^2}\notag\\
		&\la_{s_c}\eta^p N^{-s_c}
		\sum_{M\leq C_1N}\norm{u_M}{L_{t,x}^\infty}
		=\eta^p\sum_{M\leq C_1N}(M/N)^{s_c}
		M^{-s_c}\norm{u_M}{L_{t,x}^\infty}.
		\label{eq:noninteger-tail}
	\end{align}
 
		The estimates for $F_1$, $F_2$, and $P_NF_3$ in
		\eqref{eq:fixed-high-source}, \eqref{eq:low-nonlinear-diff}, and \eqref{eq:noninteger-tail}  yield
		\begin{equation}
			\norm{P_NF(u)}{L_t^\infty L_x^{3/(s_c+2)}}
			\leq C_{u,N_0}+C_{s_c}\eta^p\biggl[
			\sup_{M\geq c_1N}M^{-s_c}\norm{u_M}{L_{t,x}^\infty}
			+\sum_{M\leq C_1N}(M/N)^{s_c}M^{-s_c}\norm{u_M}{L_{t,x}^\infty}
			\biggr].\label{eq:annular-source-recurrence}
		\end{equation}
		Inserting \eqref{eq:annular-source-recurrence} into the Duhamel bound
		\eqref{eq:recurrence-reduction} proves the recurrence \eqref{eq:recurrence}.
	\end{proof}
	
	\begin{proof}[\normalfont\bfseries Proof of Proposition~\ref{prop:L4}]
		We introduce a weight to control the low frequencies in \eqref{eq:recurrence}.
		Fix $2s_c-\frac32<\alpha<s_c$. For each $\delta>0$, define the weight
		 \begin{equation}
		 	w_\delta(N)=\min\{1,(N/\delta)^\alpha\}\notag
		 \end{equation}  and the weighted supremum
		 \begin{equation}
		 	B_\delta=\sup_{N\in2^\Z}w_\delta(N)N^{-s_c}\norm{u_N}{L_{t,x}^\infty}. \notag
		 \end{equation}
		By \eqref{eq:crude-frequency}, the quantity $w_\delta(N)N^{-s_c}\norm{u_N}{L_{t,x}^\infty}$
		is bounded by $C_u\delta^{-\alpha}N^{\alpha+3/2-2s_c}$ for $N\leq\delta$ and by
		$C_uN^{3/2-2s_c}$ for $N>\delta$.
		The exponents satisfy $\alpha+3/2-2s_c>0$ and $3/2-2s_c<0$, so
		$B_\delta\leq C_u\delta^{3/2-2s_c}<\infty$ for each $\delta>0$.
		We next use the recurrence to obtain a bound uniform in $\delta$.
		
		The weight is nondecreasing and satisfies
		$w_\delta(N)/w_\delta(M)\leq\max\{1,(N/M)^\alpha\}$ for all $N,M>0$.
		For the supremum in \eqref{eq:recurrence}, we therefore have
		\begin{equation}\label{eq:weighted-supremum}
			\begin{aligned}
				w_\delta(N)\sup_{M\geq c_1N}M^{-s_c}\norm{u_M}{L_{t,x}^\infty}
				&=\sup_{M\geq c_1N}\frac{w_\delta(N)}{w_\delta(M)}
				\,\bigl[w_\delta(M)M^{-s_c}\norm{u_M}{L_{t,x}^\infty}\bigr]\\
				&\leq B_\delta\sup_{M\geq c_1N}\frac{w_\delta(N)}{w_\delta(M)}
				\leq\max\{1,c_1^{-\alpha}\}B_\delta.
			\end{aligned}
		\end{equation}
		For the sum in the recurrence, we split at $M=N$ and use $\alpha<s_c$ to obtain
		\begin{equation}\label{eq:weighted-sum}
			w_\delta(N)\sum_{M\leq C_1N}(M/N)^{s_c}M^{-s_c}\norm{u_M}{L_{t,x}^\infty}
			\leq B_\delta\sum_{M\leq C_1N}(M/N)^{s_c}\max\{1,(N/M)^\alpha\}  
			\leq C_{s_c,\alpha,C_1}B_\delta.
		\end{equation}
		We now multiply \eqref{eq:recurrence} by $w_\delta(N)$ and take the
		supremum over dyadic $N$. By \eqref{eq:weighted-supremum} and
		\eqref{eq:weighted-sum}, this gives $B_\delta\leq C_{u,N_0}+C_{s_c,\alpha}\eta^p B_\delta$.
		Choosing $\eta$ so that $C_{s_c,\alpha}\eta^p\leq1/2$ and taking $N_0$ as in
		Lemma~\ref{lem:recurrence}, we obtain $B_\delta\leq2C_{u,N_0}$ for every $\delta>0$.
		For each dyadic $N$, taking $\delta\leq N$ gives $w_\delta(N)=1$ and hence
		\eqref{eq:besov-uniform}.
		
		Combining the refined Sobolev inequality~\eqref{eq:refined-sobolev}
		with \eqref{eq:critical-bound} and \eqref{eq:besov-uniform},
		we obtain $u\in L_t^\infty L_x^4$.
		H\"older's inequality and Sobolev embedding then yield
		$F(u)\in L_t^\infty L_x^{3/(s_c+2)}$, completing the proof
		of Proposition~\ref{prop:L4}.
	\end{proof}
	
	\subsection{Low-frequency gains from the no-waste formula}
	\label{subsec:low-gain}
	
	We now use the bound on $F(u)$ from Proposition~\ref{prop:L4} and the
	no-waste Duhamel formula to estimate the low-frequency part of $u(t)$.
	The estimates involve the forward maximal operator $\Mp$ defined in
	Subsection~\ref{subsec:analytic-tools}.
	
	\begin{lemma}
		For every $M>0$ and almost every $t\geq0$, we have
		\begin{align}
			\norm{u_{\leq M}(t)}{L^{3/(1-s_c)}}
			&\la_{s_c} M^{2s_c-1}
			\Mp\!\left(\norm{F(u)}{L_x^{3/(s_c+2)}}\right)(t),
			\label{eq:low-rprime}\\
			\norm{\nabla u_{\leq M}(t)}{L^{3/(1-s_c)}}
			&\la_{s_c} M^{2s_c}
			\Mp\!\left(\norm{F(u)}{L_x^{3/(s_c+2)}}\right)(t),
			\label{eq:low-gradient}\\
			\sup_{N\in2^\Z}N^{-s_c}\norm{u_N(t)}\infty
			&\la_{s_c}
			\Mp\!\left(\norm{F(u)}{L_x^{3/(s_c+2)}}\right)(t).
			\label{eq:pointwise-besov}
		\end{align}
		Given $\eps>0$, suppose that $M>0$ is such that
		\eqref{eq:smallness} holds with $N=M$. Then, for almost every
		$t\geq0$,
		\begin{equation}\label{eq:low-L4}
			\norm{u_{\leq M}(t)}4^2
			\la_{s_c}\eps\,
			\Mp\!\left(\norm{F(u)}{L_x^{3/(s_c+2)}}\right)(t).
		\end{equation}
	\end{lemma}
	
	\begin{proof}
		Fix a dyadic $N>0$. Proposition~\ref{prop:L4} gives
		$F(u)\in L_t^\infty L_x^{3/(s_c+2)}$.   Hence
		\begin{equation}\label{eq:band-no-waste}
			u_N(t)=\ii\int_0^\infty e^{-\ii\tau\Delta}P_NF(u(t+\tau))\dd\tau
			\qquad\text{in }L^{3/(1-s_c)}.
		\end{equation}
		Applying Minkowski's inequality and \eqref{eq:dispersive-r}
		to \eqref{eq:band-no-waste}, we obtain
		\begin{equation}\label{eq:band-time-convolution}
			\norm{u_N(t)}{L^{3/(1-s_c)}}
			\la_{s_c}\int_0^\infty
			\min\{N^{2s_c+1},\tau^{-s_c-1/2}\}
			\norm{F(u(t+\tau))}{L^{3/(s_c+2)}}\dd\tau.
		\end{equation}
		We split the time integral at $\tau=N^{-2}$.  On the first interval, the definition of $\Mp$ gives
		\begin{equation}\label{eq:time-kernel-short}
			N^{2s_c+1}\int_0^{N^{-2}}\norm{F(u(t+\tau))}{L^{3/(s_c+2)}}\dd\tau
			\leq N^{2s_c-1}\Mp\!\left(\norm{F(u)}{L_x^{3/(s_c+2)}}\right)(t).
		\end{equation}
		On the remaining intervals $[2^jN^{-2},2^{j+1}N^{-2}]$, $j\geq0$, we have
		\begin{align}
			&	\int_{2^jN^{-2}}^{2^{j+1}N^{-2}}\tau^{-s_c-1/2}
			\norm{F(u(t+\tau))}{L^{3/(s_c+2)}}\dd\tau \notag\\
			&\leq (2^jN^{-2})^{-s_c-1/2}
			\int_0^{2^{j+1}N^{-2}}\norm{F(u(t+\tau))}{L^{3/(s_c+2)}}\dd\tau\notag\\
			&\leq 2^{1-j(s_c-1/2)}N^{2s_c-1}
			\Mp\!\left(\norm{F(u)}{L_x^{3/(s_c+2)}}\right)(t).
			\label{eq:time-kernel-dyadic}
		\end{align}
		Summing \eqref{eq:time-kernel-dyadic} over $j\geq0$ and substituting
		the resulting bound and \eqref{eq:time-kernel-short} into
		\eqref{eq:band-time-convolution}, we obtain
		\begin{equation}\label{eq:band-maximal}
			\norm{u_N(t)}{L^{3/(1-s_c)}}
			\la_{s_c} N^{2s_c-1}\Mp\!\left(\norm{F(u)}{L_x^{3/(s_c+2)}}\right)(t).
		\end{equation}
		
		As $2s_c-1>0$, summing \eqref{eq:band-maximal} over dyadic $N\lesssim M$
		gives \eqref{eq:low-rprime}. Applying Bernstein's inequality before
		summing supplies an additional factor of $N$ and yields \eqref{eq:low-gradient}.
		Bernstein's inequality and \eqref{eq:band-maximal} also give
		$\norm{u_N(t)}{\infty} \la_{s_c}N^{1-s_c}\norm{u_N(t)}{L^{3/(1-s_c)}} \la_{s_c}N^{s_c}\Mp\!\bigl(\norm{F(u)}{L_x^{3/(s_c+2)}}\bigr)(t)$.
	 This  proves
		\eqref{eq:pointwise-besov}.
		
		Finally, \eqref{eq:low-L4} follows from  the refined Sobolev inequality~\eqref{eq:refined-sobolev},  	\eqref{eq:smallness}, and \eqref{eq:pointwise-besov}.  
	\end{proof}
	
	\subsection{Proof of Proposition~\ref{prop:source-coupling}}
	\label{subsec:source-coupling}
 
	\begin{proof}
		By H\"older's inequality, Sobolev embedding, and the
		critical-norm bound \eqref{eq:critical-bound}, we have,  
		\begin{align*}
			\norm{F(u_{>N}(t))}{L^{3/(s_c+2)}}
			&\leq \norm{u_{>N}(t)}4^2\norm{u_{>N}(t)}{L^{6/(3-2s_c)}}^{p-1}\\*
			&\la_{s_c}\norm{u_{>N}(t)}4^2\norm{|\nabla|^{s_c}u_{>N}(t)}2^{p-1}
			\leq C_u\norm{u_{>N}(t)}4^2.
		\end{align*}
		Similarly, we bound $\norm{F(u_{\leq N}(t))}{L^{3/(s_c+2)}}$
		by $C_{s_c}\norm{u_{\leq N}(t)}4^2\norm{|\nabla|^{s_c}u_{\leq N}(t)}2^{p-1}$.
		By \eqref{eq:smallness} and \eqref{eq:low-L4}, this is at most
		$C_{s_c}\eps^p\Mp\!\bigl(\norm{F(u)}{L_x^{3/(s_c+2)}}\bigr)(t)$.
		Combining the two frequency bounds gives
		\[
		\norm{F(u(t))}{L^{3/(s_c+2)}}\leq C_u\norm{u_{>N}(t)}4^2
		+C_{s_c}\eps^p\Mp\!\left(\norm{F(u)}{L_x^{3/(s_c+2)}}\right)(t).
		\]
		Squaring this estimate and integrating over $t\in(0,T)$, we obtain
		\eqref{eq:source-coupling}.
	\end{proof}
	\section{Frequency-localized interaction Morawetz estimate}\label{s4}
	
	In this section, we prove the following spacetime estimate for $u_{>N}$.
	
	\begin{proposition}
		\label{prop:frequency-localized-Morawetz}
		For every sufficiently small $0<\eps\leq1$, there exists
		$N_0=N_0(\eps,u)>0$ such that, for all $0<N\leq N_0$ and $T>0$,
		\begin{equation}\label{eq:high-frequency-morawetz}
			\int_0^T\norm{u_{>N}(t)}4^4\dd t
			\leq 2C_uN^{1-4s_c}
			+2C_u\eps^{1/(2s_c)}
			\left\|\Mp\!\left(\norm{F(u)}{L_x^{3/(s_c+2)}}\right)
			\right\|_{L_t^2(0,T)}^2, 
		\end{equation}
		where $N_0$ is chosen so that \eqref{eq:smallness} and
		\eqref{eq:quartic-concentration} hold, and $C_u$ is independent
		of $\eps$, $N$, and $T$.
	\end{proposition}
	
We first recall the interaction Morawetz identity and establish
the necessary convolution estimates in
Subsections~\ref{subsec:morawetz-identity}
and~\ref{subsec:convolution-estimates}, respectively.
We then estimate the two localization errors separately in
Subsections~\ref{subsec:low-cancellation}
and~\ref{subsec:projected-source}.
Finally, in Subsection~\ref{subsec:morawetz-completion},
we combine these estimates to complete the proof of
Proposition~\ref{prop:frequency-localized-Morawetz}.
	
	\subsection{The interaction Morawetz identity}
	\label{subsec:morawetz-identity}
	
	Let $\phi$ be a sufficiently regular solution of $(\ii\partial_t+\Delta)\phi=F(\phi)+G$ on a compact time interval.
	Define the interaction action by
	\[
	\mathscr M[\phi](t)=2\Imag\iint|\phi(t,y)|^2 \frac{x-y}{|x-y|}\cdot\overline{\phi(t,x)}\nabla\phi(t,x)\dd x\dd y.
	\]
	The following half-derivative estimate controls the interaction action:
	\begin{equation}\label{eq:momentum-duality}
		\sup_{y\in\R^3}\left|\int\frac{x-y}{|x-y|}\cdot\overline{f(x)}\nabla g(x)\dd x\right|
		\la\norm{|\nabla|^{1/2}f}2\norm{|\nabla|^{1/2}g}2. 
	\end{equation}
	
	Define the mass and momentum brackets by $\{G,\phi\}_m=\Imag(G\bar\phi)$ and
	$\{G,\phi\}_P=\Real(G\nabla\bar\phi-\phi\nabla\bar G)$, respectively.
	For $a(x)=|x|$, the interaction Morawetz identity \cite[Proposition~6.2]{KVquintic} takes the form
	\begin{align}
		\frac{\dd}{\dd t}\mathscr M[\phi]
		&=8\pi\int|\phi|^4\dd x
		+4\iint\partial_{jk}|x-y|\,|\phi(y)|^2
		\Real(\partial_j\bar\phi\partial_k\phi)(x)\dd x\dd y\notag\\
		&\quad-4\iint\partial_{jk}|x-y|\,
		\Imag(\bar\phi\partial_j\phi)(x)\Imag(\bar\phi\partial_k\phi)(y)\dd x\dd y
		+\frac{4p}{p+2}\int\bigl(|x|^{-1}*|\phi|^2\bigr)|\phi|^{p+2}\dd x\label{eq:full-identity}\\
		&\quad+2\iint|\phi(y)|^2\frac{x-y}{|x-y|}\cdot\{G,\phi\}_P(x)\dd x\dd y
		+4\iint\{G,\phi\}_m(y)\frac{x-y}{|x-y|}\cdot\Imag(\bar\phi\nabla\phi)(x)\dd x\dd y.\notag
	\end{align}
	By the positivity estimate in \cite[(7.2)--(7.3)]{Murphy}, the sum
	of the second and third terms on the right-hand side of
	\eqref{eq:full-identity} is nonnegative. The fourth term is also
	nonnegative since $p>0$ and $|x|^{-1}*|\phi|^2\geq0$. It follows that
	\begin{align*}
		\frac{\dd}{\dd t}\mathscr M[\phi](t)
		&\geq 8\pi\norm{\phi(t)}4^4
		+2\iint|\phi(y)|^2\nabla a(x-y)\cdot\{G,\phi\}_P(x)\dd x\dd y\\
		&\quad+4\iint\{G,\phi\}_m(y)\nabla a(x-y)\cdot
		\Imag(\bar\phi\nabla\phi)(x)\dd x\dd y.
	\end{align*}
	
	The equation for $u_{>N}$ is $(\ii\partial_t+\Delta)u_{>N}=F(u_{>N})+\mathcal E_N[u]$,
	where $\mathcal E_N[u]=P_{>N}F(u)-F(u_{>N})$.
Applying the preceding inequality with $\phi=u_{>N}$
	and $G=\mathcal E_N[u]$ gives
	\begin{equation}\label{eq:morawetz-differential}
		\frac{\dd}{\dd t}\mathscr M[u_{>N}](t)
		\geq8\pi\norm{u_{>N}(t)}4^4+\Err_N[u](t).
	\end{equation}
	Whenever \eqref{eq:smallness} holds,
	\eqref{eq:momentum-duality} and Bernstein's inequality give
	\begin{equation}\label{eq:action-bound}
		\sup_{t\geq0}|\mathscr M[u_{>N}](t)|
		\lau\eps^2N^{1-4s_c}\lau N^{1-4s_c},\qquad 0<\eps\leq1.
	\end{equation}
	
	The localization error in \eqref{eq:morawetz-differential} is
	\begin{align*}
		\Err_N[u](t):={}&2\iint|u_{>N}(y)|^2\frac{x-y}{|x-y|}
		\cdot\{\mathcal E_N[u],u_{>N}\}_P(x)\dd x\dd y\\
		&+4\iint\{\mathcal E_N[u],u_{>N}\}_m(y)\frac{x-y}{|x-y|}
		\cdot\Imag(\overline{u_{>N}}\nabla u_{>N})(x)\dd x\dd y.
	\end{align*}

	Writing
	$\mathcal E_N[u]=F(u)-F(u_{>N})-P_{\leq N}F(u)$,
	we split the error as $\Err_N[u](t)=I(t)+II(t)$, where
	\begin{equation}\label{eq:I-definition}
		\begin{split}
			I(t):={}&2\iint|u_{>N}(y)|^2\frac{x-y}{|x-y|}\cdot
			\{F(u)-F(u_{>N}),u_{>N}\}_P(x)\dd x\dd y\\
			&+4\iint\{F(u)-F(u_{>N}),u_{>N}\}_m(y)\,
			\frac{x-y}{|x-y|}\cdot\Imag(\overline{u_{>N}}\nabla u_{>N})(x)\dd x\dd y,
		\end{split}
	\end{equation}
	and  
	\begin{equation}\label{eq:II-definition}
		\begin{split}
			II(t):={}&-2\iint|u_{>N}(y)|^2\frac{x-y}{|x-y|}\cdot
			\{P_{\leq N}F(u),u_{>N}\}_P(x)\dd x\dd y\\
			&-4\iint\{P_{\leq N}F(u),u_{>N}\}_m(y)\,
			\frac{x-y}{|x-y|}\cdot\Imag(\overline{u_{>N}}\nabla u_{>N})(x)\dd x\dd y.
		\end{split}
	\end{equation}
	
	Before estimating $I$ and $II$, we record the necessary
	convolution bounds in the next subsection.
	%%%%%%%%%%%%%%%%%%%%%%%%%%%%%%
	\subsection{Convolution estimates}
	\label{subsec:convolution-estimates}

	\begin{proposition}\label{prop:fields}
		Let $\frac34<s_c<1$. For every $\phi\in H^{s_c}(\R^3)$,
		the following estimates hold:
		\begin{gather}\label{eq:field-q}
			\left\|\frac{x}{|x|}*|\phi|^2\right\|_\infty\leq\norm\phi2^2,\\
			\label{eq:field-qm}
			\sup_y\left|\Imag\int\frac{x-y}{|x-y|}\cdot\bar\phi\nabla\phi\dd x\right|
			+\bigl\||x|^{-1}*|\phi|^2\bigr\|_\infty
			\la_{s_c}\norm\phi2^{2-1/s_c}\norm{|\nabla|^{s_c}\phi}2^{1/s_c},\\
			\label{eq:field-gradqm}
			\bigl\|\nabla^2|x|*\Imag(\bar\phi\nabla\phi)\bigr\|_{L^{6/(5-4s_c)}}
			\la_{s_c}\norm\phi2^{1/(2s_c)}\norm{|\nabla|^{s_c}\phi}2^{2-1/(2s_c)},
		\end{gather}
		and
		\begin{equation}\label{eq:field-others}
			\bigl\|\nabla^2|x|*|\phi|^2\bigr\|_6
			+\bigl\||x|^{-1}*|\phi|^2\bigr\|_6
			+\bigl\|\nabla(|x|^{-1})*|\phi|^2\bigr\|_2
			\la_{s_c}\norm\phi2^{2-1/(2s_c)}\norm{|\nabla|^{s_c}\phi}2^{1/(2s_c)},
		\end{equation}
		where the implicit constants depend only on $s_c$. 
	\end{proposition}

	\begin{proof}
	Estimate~\eqref{eq:field-q} follows directly from
	Young's convolution inequality.
		For the momentum integral in \eqref{eq:field-qm}, we apply
		\eqref{eq:momentum-duality} with $f=g=\phi$ to obtain the bound
		$C\norm{\phi}{\Hs{1/2}}^2$. The fractional Hardy inequality gives the
		same bound for the Coulomb potential, uniformly in $y$.
		Interpolating $\Hs{1/2}$ between $L^2$ and $\Hs{s_c}$ now yields
		\eqref{eq:field-qm}.
		
		To prove \eqref{eq:field-gradqm}, we use the   embedding
		$\Hs{2s_c-1}(\R^3)\hookrightarrow L_x^{6/(5-4s_c)}(\R^3)$
		and Plancherel's theorem. Since the Fourier multiplier for convolution
		with $\nabla^2|x|$ is bounded by $C|\xi|^{-2}$, we obtain
		\[
		\bigl\|\nabla^2|x|*\Imag(\bar\phi\nabla\phi)\bigr\|_{L_x^{6/(5-4s_c)}}
		\la_{s_c}\norm{\bar\phi\nabla\phi}{\Hs{2s_c-3}}
		\la_{s_c}\norm\phi{\Hs{s_c-1/2}}\norm\phi{\Hs{s_c}}
		\la_{s_c}\norm\phi2^{1/(2s_c)}\norm{|\nabla|^{s_c}\phi}2^{2-1/(2s_c)},
		\]
		where the second inequality follows from    Lemma~\ref{lem:product},
		and the last follows by interpolation.

		Finally, we prove (\ref{eq:field-others}). Since $|\nabla^2|x||\la |x|^{-1}$ and $|\nabla(|x|^{-1})|=|x|^{-2}$,
		Sobolev embedding $\dot H^1(\R^3)\hookrightarrow L^6(\R^3)$ applied
		to $|x|^{-1}*|\phi|^2$ and the Hardy--Littlewood--Sobolev inequality give
		\begin{align*}
			\bigl\|\nabla^2|x|*|\phi|^2\bigr\|_6
			&\la\bigl\||x|^{-1}*|\phi|^2\bigr\|_6
			\la\norm{|\phi|^2}{6/5}=\norm\phi{12/5}^2\la\norm{|\nabla|^{1/4}\phi}2^2,\\
			\bigl\|\nabla(|x|^{-1})*|\phi|^2\bigr\|_2
			&\leq\bigl\||x|^{-2}*|\phi|^2\bigr\|_2
			\la\norm{|\phi|^2}{6/5}=\norm\phi{12/5}^2\la\norm{|\nabla|^{1/4}\phi}2^2.
		\end{align*}
	Interpolating between $L^2$ and $\Hs{s_c}$ now yields
	\eqref{eq:field-others}, completing the proof of
	Proposition~\ref{prop:fields}.
	\end{proof}

	Fix $0<\eps\leq1$ and $0<N\leq N_0(\eps,u)$ as in Lemma~\ref{lem:smallness}.
	By \eqref{eq:smallness} and the critical-norm bound \eqref{eq:critical-bound},
	using the boundedness of $P_{>N}$ on $\Hs{s_c}$, we have
	\begin{equation}\label{eq:truncated-input-norms-detail}
		\norm{u_{>N}}{L_t^\infty L_x^2}\leq\eps N^{-s_c},\qquad
		\norm{|\nabla|^{s_c}u_{>N}}{L_t^\infty L_x^2}\lau1.
	\end{equation}
Applying Proposition~\ref{prop:fields} to $u_{>N}(t)$ and
using \eqref{eq:truncated-input-norms-detail}, we obtain
the following estimates, which will be used to control
the error terms $I$ and $II$ defined in
\eqref{eq:I-definition} and \eqref{eq:II-definition}, respectively.
	\begin{itemize}
		\item The density estimate \eqref{eq:field-q} gives
		\begin{equation}\label{eq:q-small}
			\left\|\frac{x}{|x|}*|u_{>N}|^2\right\|_{L_{t,x}^\infty}
			\leq \norm{u_{>N}}{L_t^\infty L_x^2}^2\leq\eps^2N^{-2s_c}.
		\end{equation}
		
		\item For the momentum integral and the Coulomb potential, \eqref{eq:field-qm} gives
		\begin{equation}\label{eq:qm-small}
			\begin{split}
				&\sup_{t,y}\left|\Imag\int\frac{x-y}{|x-y|}\cdot
				(\overline{u_{>N}}\nabla u_{>N})(t,x)\dd x\right|
				+\bigl\||x|^{-1}*|u_{>N}|^2\bigr\|_{L_{t,x}^\infty}\\
				&\qquad\la_{s_c}\norm{u_{>N}}{L_t^\infty L_x^2}^{2-1/s_c}
				\norm{|\nabla|^{s_c}u_{>N}}{L_t^\infty L_x^2}^{1/s_c}
				\lau\eps^{2-1/s_c}N^{1-2s_c}.
			\end{split}
		\end{equation}
		
		\item For the convolution of $\nabla^2|x|$ with the momentum density, \eqref{eq:field-gradqm} gives
		\begin{equation}\label{eq:gradqm-small}
			\bigl\|\nabla^2|x|*\Imag(\overline{u_{>N}}\nabla u_{>N})\bigr\|_{L_t^\infty L_x^{6/(5-4s_c)}}
			\la_{s_c}\norm{u_{>N}}{L_t^\infty L_x^2}^{1/(2s_c)}
			\norm{|\nabla|^{s_c}u_{>N}}{L_t^\infty L_x^2}^{2-1/(2s_c)}
			\lau\eps^{1/(2s_c)}N^{-1/2}.
		\end{equation}
		
		\item For the remaining density convolutions, \eqref{eq:field-others} gives
		\begin{equation}\label{eq:other-small}
			\begin{split}
				&\bigl\|\nabla^2|x|*|u_{>N}|^2\bigr\|_{L_t^\infty L_x^6}
				+\bigl\||x|^{-1}*|u_{>N}|^2\bigr\|_{L_t^\infty L_x^6}
				+\bigl\|\nabla(|x|^{-1})*|u_{>N}|^2\bigr\|_{L_t^\infty L_x^2}\\
				&\qquad\la_{s_c}\norm{u_{>N}}{L_t^\infty L_x^2}^{2-1/(2s_c)}
				\norm{|\nabla|^{s_c}u_{>N}}{L_t^\infty L_x^2}^{1/(2s_c)}
				\lau\eps^{2-1/(2s_c)}N^{1/2-2s_c}.
			\end{split}
		\end{equation}
	\end{itemize}
	
	\subsection{The estimate of $I$}
	\label{subsec:low-cancellation} 
	
	In this subsection, we  control  $I$ defined in \eqref{eq:I-definition}.
	
	We write $I=I_m+I_P$, where $I_m$ and $I_P$ are the mass- and
	momentum-bracket contributions,  respectively.  
	
	\noindent \textbf{The mass contribution $I_m$.}
	Since $u_{>N}=u-u_{\leq N}$ and $\Imag(F(z)\bar z)=0$,
	\begin{equation*}
		\{F(u)-F(u_{>N}),u_{>N}\}_m
		=\Imag\bigl(F(u)\overline{u_{>N}}\bigr)
		=-\Imag\bigl(F(u)\overline{u_{\leq N}}\bigr).
	\end{equation*}
	By H\"older,   \eqref{eq:qm-small} and \eqref{eq:low-rprime},  we obtain 
	\begin{align*}
		|I_m(t)|
		&\leq4\sup_y\left|\Imag\int\frac{x-y}{|x-y|}\cdot\overline{u_{>N}}\nabla u_{>N}(x)\dd x\right|
		\norm{F(u(t))}{L^{3/(s_c+2)}}\norm{u_{\leq N}(t)}{L^{3/(1-s_c)}}\\
		&\lau\eps^{2-1/s_c}N^{1-2s_c}N^{2s_c-1}\norm{F(u(t))}{L^{3/(s_c+2)}}
		\Mp\!\left(\norm{F(u)}{L_x^{3/(s_c+2)}}\right)(t)\\
		&\lau\eps^{2-1/s_c}\left[\Mp\!\left(\norm{F(u)}{L_x^{3/(s_c+2)}}\right)(t)\right]^2.
	\end{align*}

	\begin{proof}[\textbf{The momentum contribution $I_P$.}]
By direct computation, we have
		\begin{align*}
			\{F(u)-F(u_{>N}),u_{>N}\}_P
			&=\{F(u),u\}_P-\{F(u_{>N}),u_{>N}\}_P-\{F(u),u_{\leq N}\}_P\\
			&=-\frac p{p+2}\nabla\bigl(|u|^{p+2}-|u_{>N}|^{p+2}\bigr)
			-2\Real(F(u)\nabla\overline{u_{\leq N}})
			+\nabla\Real(F(u)\overline{u_{\leq N}}).
		\end{align*}
		Integrating   by parts and using $\Div_x[(x-y)/|x-y|]=2/|x-y|$, we obtain
		\begin{equation}\label{eq:nonlinear-momentum}
			\begin{aligned}
			 I_P(t)&=2\iint|u_{>N}(y)|^2\frac{x-y}{|x-y|}\cdot
				\{F(u)-F(u_{>N}),u_{>N}\}_P(x)\dd x\dd y\\
				&=4\int\bigl(|x|^{-1}*|u_{>N}|^2\bigr)
				\left[\frac p{p+2}\bigl(|u|^{p+2}-|u_{>N}|^{p+2}\bigr)
				-\Real(F(u)\overline{u_{\leq N}})\right]\dd x\\
				&\qquad{}-4\int\left(\frac{x}{|x|}*|u_{>N}|^2\right)
				\cdot\Real(F(u)\nabla\overline{u_{\leq N}})\dd x.
			\end{aligned}
		\end{equation}
		By H\"older's inequality, \eqref{eq:q-small}--\eqref{eq:qm-small},
		and the $L^q$-boundedness of Littlewood--Paley projections,
		it follows from \eqref{eq:nonlinear-momentum} that for almost
		every $t\geq0$,
		\begin{align*}
			|I_P(t)|
			&\la_p\bigl\||x|^{-1}*|u_{>N}|^2\bigr\|_\infty
			\left(\norm{|u|^{p+2}-|u_{>N}|^{p+2}}1+\norm{F(u)\overline{u_{\leq N}}}1\right)\\
			&\qquad{}+\left\|\frac{x}{|x|}*|u_{>N}|^2\right\|_\infty
			\norm{F(u)\nabla\overline{u_{\leq N}}}1\\
			&\la_p\bigl\||x|^{-1}*|u_{>N}|^2\bigr\|_\infty
			\norm{u_{\leq N}}{3/(1-s_c)}
			\left(\norm{F(u)}{3/(s_c+2)}+\norm{F(u_{>N})}{3/(s_c+2)}\right)\\
			&\qquad{}+\left\|\frac{x}{|x|}*|u_{>N}|^2\right\|_\infty
			\norm{\nabla u_{\leq N}}{3/(1-s_c)}\norm{F(u)}{3/(s_c+2)}\\
			&\lau\left(\eps^{2-1/s_c}N^{1-2s_c}\norm{u_{\leq N}(t)}{3/(1-s_c)}
			+\eps^2N^{-2s_c}\norm{\nabla u_{\leq N}(t)}{3/(1-s_c)}\right)
			\norm{F(u(t))}{3/(s_c+2)}\\
			&\lau(\eps^{2-1/s_c}+\eps^2)
			\left[\Mp\!\left(\norm{F(u)}{L_x^{3/(s_c+2)}}\right)(t)\right]^2,
		\end{align*}
		where the last step uses \eqref{eq:low-rprime}, \eqref{eq:low-gradient}, and
		$g(t)\leq\Mp g(t)$ for $g(t)=\norm{F(u(t))}{3/(s_c+2)}$.
		
		Combining the two contributions gives
		\begin{equation}\label{eq:low-error-bound}
			\int_0^T|I(t)|\dd t\lau(\eps^{2-1/s_c}+\eps^2)
			\left\|\Mp\!\left(\norm{F(u)}{L_x^{3/(s_c+2)}}\right)\right\|_{L_t^2(0,T)}^2.
		\end{equation}
	\end{proof}

	\subsection{The estimate of $II$}
	\label{subsec:projected-source}
	
	In this subsection, we  control $II$ defined in \eqref{eq:II-definition}.  
	
		For the momentum bracket, integration by parts gives
	\begin{equation}\label{eq:projection-momentum}
		\begin{aligned}
			&\iint|u_{>N}(y)|^2\frac{x-y}{|x-y|}\cdot
			\{P_{\leq N}F(u),u_{>N}\}_P(x)\dd x\dd y\\
			&\quad=-2\Real\int\overline{u_{>N}}
			\left[\bigl(|x|^{-1}*|u_{>N}|^2\bigr)P_{\leq N}F(u)
			+\left(\frac{x}{|x|}*|u_{>N}|^2\right)\cdot\nabla P_{\leq N}F(u)\right]\dd x\\
			&\quad=2\Real\int\overline{\nabla\Delta^{-1}u_{>N}}\cdot\nabla
			\left[\bigl(|x|^{-1}*|u_{>N}|^2\bigr)P_{\leq N}F(u)
			+\left(\frac{x}{|x|}*|u_{>N}|^2\right)\cdot\nabla P_{\leq N}F(u)\right]\dd x.
		\end{aligned}
	\end{equation}
 
	For the mass bracket, we similarly obtain
	\begin{equation}\label{eq:projection-mass}
		\begin{aligned}
			&\iint\Imag\!\left(P_{\leq N}F(u)\overline{u_{>N}}\right)(y)
			\frac{x-y}{|x-y|}\cdot\Imag(\overline{u_{>N}}\nabla u_{>N})(x)\dd x\dd y\\
			&\quad=-\Imag\int\overline{\nabla\Delta^{-1}u_{>N}(y)}\cdot\nabla_y
			\left[P_{\leq N}F(u)(y)\,
			\Imag\int\frac{x-y}{|x-y|}\cdot\overline{u_{>N}(x)}\nabla u_{>N}(x)\dd x\right]\dd y.
		\end{aligned}
	\end{equation}
	
 We use the following two estimates to bound the momentum
	and mass terms in \eqref{eq:projection-momentum} and \eqref{eq:projection-mass}
	and hence to obtain \eqref{eq:II-six-products}.
	
\begin{itemize}
	\item \emph{High-frequency factor.} Take $0<N\leq N_1$ as in Lemma~\ref{lem:concentration}.
	Applying the triangle inequality to the dyadic decomposition and using the long-time Strichartz estimate in
	Lemma~\ref{lem:long-time-Strichartz} gives
	\begin{equation}\label{eq:high-frequency-factor}
		\begin{aligned}
			\norm{\nabla\Delta^{-1}u_{>N}}{L_t^2L_x^6}
			&\lau\sum_{M\gtrsim N}M^{-1-s_c}
			\left[1+M^{2s_c-1/2}\left(\int_0^T N(t)^{3-4s_c}\dd t\right)^{1/2}\right]\\
			&\lau N^{-1-s_c}+N^{s_c-3/2}\left(\int_0^T N(t)^{3-4s_c}\dd t\right)^{1/2}\\
			&\lau N^{s_c-3/2}\left(N^{1-4s_c}+\norm{u_{>N}}{L_{t,x}^4}^4\right)^{1/2}.
		\end{aligned}
	\end{equation}
	
	\item \emph{Projected source.} Bernstein's inequality gives, for $j=0,1,2$ and $b\geq3/(s_c+2)$,
	\begin{equation}\label{eq:projected-source-bound}
		\norm{\nabla^jP_{\leq N}F(u)}{L_t^2L_x^b}
		\la_{s_c,b}N^{j+s_c+2-3/b}
		\norm{F(u)}{L_t^2L_x^{3/(s_c+2)}}.
	\end{equation}
\end{itemize}

\begin{proof}[\textbf{The estimate of $II$.}]
	Expanding the gradient in \eqref{eq:projection-momentum},
	we group the resulting terms according to the number of
	derivatives falling on $P_{\leq N}F(u)$.
	H\"older's inequality in space and time then yields the
	following three products. In each case, we estimate the
	first two factors by \eqref{eq:high-frequency-factor}
	and \eqref{eq:projected-source-bound}, respectively,
	and the remaining factor by either \eqref{eq:q-small}
	or \eqref{eq:other-small}.
		
		\begin{align*}
			II_1(T)&:=\norm{\nabla\Delta^{-1}u_{>N}}{L_t^2L_x^6}
			\norm{P_{\leq N}F(u)}{L_t^2L_x^3}
			\bigl\|\nabla(|x|^{-1})*|u_{>N}|^2\bigr\|_{L_t^\infty L_x^2}\\*
			&\lau \left[N^{s_c-3/2}\bigl(N^{1-4s_c}+\norm{u_{>N}}{L_{t,x}^4}^4\bigr)^{1/2}\right]
			\left[N^{s_c+1}\norm{F(u)}{L_t^2L_x^{3/(s_c+2)}}\right]
			\left[\eps^{2-1/(2s_c)}N^{1/2-2s_c}\right]\\*
			&=\eps^{2-1/(2s_c)}\norm{F(u)}{L_t^2L_x^{3/(s_c+2)}}\left(N^{1-4s_c}+\norm{u_{>N}}{L_{t,x}^4}^4\right)^{1/2}.\\[0.7ex]
			II_2(T)&:=\norm{\nabla\Delta^{-1}u_{>N}}{L_t^2L_x^6}
			\norm{\nabla P_{\leq N}F(u)}{L_t^2L_x^{3/2}}
			\left(\bigl\||x|^{-1}*|u_{>N}|^2\bigr\|_{L_t^\infty L_x^6}
			+\bigl\|\nabla^2|x|*|u_{>N}|^2\bigr\|_{L_t^\infty L_x^6}\right)\\*
			&\lau \left[N^{s_c-3/2}\bigl(N^{1-4s_c}+\norm{u_{>N}}{L_{t,x}^4}^4\bigr)^{1/2}\right]
			\left[N^{s_c+1}\norm{F(u)}{L_t^2L_x^{3/(s_c+2)}}\right]
			\left[\eps^{2-1/(2s_c)}N^{1/2-2s_c}\right]\\*
			&=\eps^{2-1/(2s_c)}\norm{F(u)}{L_t^2L_x^{3/(s_c+2)}}\left(N^{1-4s_c}+\norm{u_{>N}}{L_{t,x}^4}^4\right)^{1/2}.\\[0.7ex]
			II_3(T)&:=\norm{\nabla\Delta^{-1}u_{>N}}{L_t^2L_x^6}
			\norm{\nabla^2P_{\leq N}F(u)}{L_t^2L_x^{6/5}}
			\left\|\frac{x}{|x|}*|u_{>N}|^2\right\|_{L_{t,x}^\infty}\\*
			&\lau \left[N^{s_c-3/2}\bigl(N^{1-4s_c}+\norm{u_{>N}}{L_{t,x}^4}^4\bigr)^{1/2}\right]
			\left[N^{s_c+3/2}\norm{F(u)}{L_t^2L_x^{3/(s_c+2)}}\right]
			\left[\eps^{2}N^{-2s_c}\right]\\*
			&=\eps^{2}\norm{F(u)}{L_t^2L_x^{3/(s_c+2)}}\left(N^{1-4s_c}+\norm{u_{>N}}{L_{t,x}^4}^4\right)^{1/2}.
		\end{align*}
		
		In the mass identity \eqref{eq:projection-mass}, the gradient falls either
		on the momentum integral or on $P_{\leq N}F(u)$. Applying
		\eqref{eq:gradqm-small} in the first case and \eqref{eq:qm-small}
		in the second gives
		
		\begin{align*}
			II_4(T)&:=\norm{\nabla\Delta^{-1}u_{>N}}{L_t^2L_x^6}
			\norm{P_{\leq N}F(u)}{L_t^2L_x^{3/(2s_c)}}
			\bigl\|\nabla^2|x|*\Imag(\overline{u_{>N}}\nabla u_{>N})\bigr\|_{L_t^\infty L_x^{6/(5-4s_c)}}\\*
			&\lau \left[N^{s_c-3/2}\bigl(N^{1-4s_c}+\norm{u_{>N}}{L_{t,x}^4}^4\bigr)^{1/2}\right]
			\left[N^{2-s_c}\norm{F(u)}{L_t^2L_x^{3/(s_c+2)}}\right]
			\left[\eps^{1/(2s_c)}N^{-1/2}\right]\\*
			&=\eps^{1/(2s_c)}\norm{F(u)}{L_t^2L_x^{3/(s_c+2)}}\left(N^{1-4s_c}+\norm{u_{>N}}{L_{t,x}^4}^4\right)^{1/2}.\\[0.7ex]
			II_5(T)&:=\norm{\nabla\Delta^{-1}u_{>N}}{L_t^2L_x^6}
			\norm{\nabla P_{\leq N}F(u)}{L_t^2L_x^{6/5}}
			\sup_{t\in[0,T],\,y\in\R^3}\left|\Imag\int\frac{x-y}{|x-y|}\cdot(\overline{u_{>N}}\nabla u_{>N})(t,x)\dd x\right|\\*
			&\lau \left[N^{s_c-3/2}\bigl(N^{1-4s_c}+\norm{u_{>N}}{L_{t,x}^4}^4\bigr)^{1/2}\right]
			\left[N^{s_c+1/2}\norm{F(u)}{L_t^2L_x^{3/(s_c+2)}}\right]
			\left[\eps^{2-1/s_c}N^{1-2s_c}\right]\\*
			&=\eps^{2-1/s_c}\norm{F(u)}{L_t^2L_x^{3/(s_c+2)}}\left(N^{1-4s_c}+\norm{u_{>N}}{L_{t,x}^4}^4\right)^{1/2}.
		\end{align*}

		Summing the five bounds and using $0<\eps\leq1$ and $s_c>3/4$, we obtain
		\begin{equation}\label{eq:II-six-products}
			\int_0^T|II(t)|\dd t\la\sum_{j=1}^5II_j(T)
			\lau\eps^{1/(2s_c)}\norm{F(u)}{L_t^2L_x^{3/(s_c+2)}}
			\left(N^{1-4s_c}+\norm{u_{>N}}{L_{t,x}^4}^4\right)^{1/2}.
		\end{equation}
	\end{proof}
	
	\subsection{The proof of Proposition~\ref{prop:frequency-localized-Morawetz}}
	\label{subsec:morawetz-completion}
	
	\begin{proof}
		Fix $T>0$ and $0<\eps\leq1$, and take $0<N\leq N_0(\eps,u)$ as in
		Proposition~\ref{prop:frequency-localized-Morawetz}. Write
		$g(t)=\norm{F(u(t))}{L_x^{3/(s_c+2)}}$ and take all time norms over $(0,T)$.

		Since $\Err_N[u]=I+II$, the bounds \eqref{eq:low-error-bound} and
		\eqref{eq:II-six-products} give
		\begin{equation}\label{eq:integrated-localization-error}
			\begin{aligned}
				\left|\int_0^T\Err_N[u](t)\dd t\right|
				&\lau (\eps^{2-1/s_c}+\eps^2)\norm{\Mp g}{L_t^2}^2
				+\eps^{1/(2s_c)}\norm g{L_t^2}
				\left(N^{1-4s_c}+\norm{u_{>N}}{L_{t,x}^4}^4\right)^{1/2}.
			\end{aligned}
		\end{equation}
	Integrating \eqref{eq:morawetz-differential} over $(0,T)$ and using
	\eqref{eq:action-bound} and \eqref{eq:integrated-localization-error},
	we obtain
	\begin{align*}
		8\pi\norm{u_{>N}}{L_{t,x}^4}^4
		&\leq \mathscr M[u_{>N}](T)-\mathscr M[u_{>N}](0)
		-\int_0^T\Err_N[u](t)\dd t\\
		&\lau N^{1-4s_c}+\eps^{1/(2s_c)}\left[
		\norm{\Mp g}{L_t^2}^2+\norm g{L_t^2}
		\left(N^{1-4s_c}+\norm{u_{>N}}{L_{t,x}^4}^4\right)^{1/2}\right]\\
		&\lau N^{1-4s_c}+\eps^{1/(2s_c)}
		\left(\norm{u_{>N}}{L_{t,x}^4}^4+\norm{\Mp g}{L_t^2}^2\right),
	\end{align*}
	where we used $1/(2s_c)<2-1/s_c<2$, $\eps\leq1$ in the
	second inequality, and Young's inequality together with
	$g\leq\Mp g$ in the last.
	Choosing $\eps>0$ sufficiently small, we absorb the quartic
	term into the left-hand side to obtain
	\eqref{eq:high-frequency-morawetz}.
	This completes the proof of
	Proposition~\ref{prop:frequency-localized-Morawetz}.
	\end{proof}

	\medskip
	\noindent\textbf{Funding.}
	Xuan Liu is supported by the National Natural Science Foundation of China
	(Grant No.~12501314).
	Chengbin Xu is partially supported by the National Natural Science Foundation
	of China (Grant No.~12401296) and the Qinghai Natural Science Foundation
	(Grant No.~2024-ZJ-976).
		
 \medskip
 \noindent\textbf{Declaration of AI use.}
 During the preparation of this manuscript, the authors used
 ChatGPT for mathematical discussions, the development and
 verification of preliminary arguments, editorial revision,
 assistance with \LaTeX{} typesetting, and checks of references
 and internal consistency. The authors retain full responsibility
 for the mathematical arguments, results, and final text.

	\bigskip
	\begingroup 
	\small
	\noindent\begin{minipage}{\textwidth}
		\textsc{Xuan Liu}\\
		School of Mathematics, Hangzhou Normal University\\
		Hangzhou 311121, China\\
		\textit{Email address:} \href{mailto:liuxuan95@hznu.edu.cn}{\texttt{liuxuan95@hznu.edu.cn}}
	\end{minipage}
	\par\medskip
	\noindent\begin{minipage}{\textwidth}
		\textsc{Chengbin Xu}\\
		School of Mathematics and Statistics, Qinghai Normal University\\
		Xining, Qinghai 810008, China\\
		\textit{Email address:} \href{mailto:xcbsph@163.com}{\texttt{xcbsph@163.com}}
	\end{minipage}
	\par
	\endgroup
	
\end{document}